\documentclass[11pt,a4paper]{amsart}

\usepackage{amssymb,amsmath,amsthm}
\usepackage{xcolor}
\usepackage{bbm}
\usepackage{hyperref,url}
\usepackage[noabbrev,capitalise]{cleveref}
\usepackage{ulem}
\usepackage{verbatim}

\usepackage[utf8]{inputenc}
\usepackage[T1]{fontenc}

\newcommand{\R}{\mathbb{R}}
\newcommand{\T}{\mathbb{TP}}
\newcommand{\graph}{\mathcal{G}}
\newcommand{\poly}{\mathcal{P}}
\newcommand{\tree}{\mathcal{T}}
\newcommand{\zono}{\mathcal{Z}}
\newcommand{\matr}{\mathcal{M}}
\newcommand{\dsone}{\mathbf{1}}
\newcommand{\dszero}{\mathbf{0}}

\newcommand{\dist}{\operatorname{dist}}

 \usepackage[disable]{todonotes} %choose [disable] or []
 
\makeatletter
\newcommand*\iftodonotes{%
  \if@todonotes@disabled
    \expandafter\@secondoftwo
  \else
    \expandafter\@firstoftwo
  \fi
}
\makeatother

\iftodonotes
  {} % shows the 'ignore' parts
  {\usepackage{comment}\excludecomment{ignore}} % ignores the 'ignore' parts}

\definecolor{darkblue}{rgb}{0,0,0.7} % darkblue color
\newcommand{\darkblue}{\color{darkblue}} % darkblue command
\newcommand{\defn}[1]{\textsl{\darkblue #1}} % emphasis of a definition

\newtheorem{theorem}{Theorem}[section]

\newtheorem{lemma}[theorem]{Lemma}
\newtheorem{corollary}[theorem]{Corollary}
\newtheorem{proposition}[theorem]{Proposition}
\theoremstyle{definition}
\newtheorem{definition}[theorem]{Definition}
\newtheorem{example}[theorem]{Example}

\newtheorem{remark}[theorem]{Remark}

\newtheorem*{theorem*}{Theorem}
\newtheorem*{corollary*}{Corollary}
\newtheorem*{remark*}{Remark}

\newtheorem{theorem-intro}{Theorem}

\title{Alcoved zonotopes and their metric trees}
\author{Francisco Criado \and Francisco Santos
}

\thanks{%
    Supported by grant PID2022-137283NB-C21
    of MCIN/AEI/10.13039/501100011033.%
}%

\address[Francisco Criado]{
Departamento de Matem\'aticas, CUNEF Universidad, Ma\-drid, Spain
}
\email{francisco.criado@cunef.edu}

\address[Francisco Santos]{
  Departamento de Matem\'{a}ticas, Estad\'{i}stica y Computaci\'{o}n,
  Universidad de Cantabria,
   Santander, Spain
  }
\email{francisco.santos@unican.es}

\begin{document}

\maketitle

\begin{abstract}
We study \emph{zonotropes}, the polytopes that are simultaneously polytropes (or alcoved) and zonotopes.

Every matrix of distances (not necessarily symmetric or nonnegative, but satisfying the triangle inequality) is the support function of a polytrope. We show that a polytrope is a (centered) zonotope if, and only if, the matrix is a tree metric.
This gives a natural bijection between tree metrics (equivalently, metric trees) and centered zonotropes, and shows that the combinatorial types of zonotropes coincide with the graphical outerplanar zonotopes.

Every zonotrope comes with a natural embedding of the corresponding metric tree in it; via this embedding the sites of the tree are mapped to the extreme points of the zonotrope as a tropical convex hull.
\end{abstract}

\tableofcontents

\section{Introduction}

A \defn{polytrope} is a polytope defined by inequalities of the form $x_i-x_j \le c_{i,j}$ in $\R^n/ \R \dsone$. Their name comes from the fact that they are the convex hulls of finitely many points both in the usual sense and in the tropical sense~\cite[Chapter 6]{Joswig-etc}. They are the same as the \defn{alcoved polytopes} (of type A)~\cite{LaPo-alcovedI,LaPo-alcovedII}, having normal fans in the root system of type A:
\[
A_{n-1}:=\{e_i-e_j : i,j \in [n]\}.
\]
They are the same as the \defn{weighted digraph polytopes} or \defn{potential polytopes} that appear in combinatorial optimization when studying shortest paths in weighted graphs~\cite[Sect. 3.4]{Joswig-etc}, \cite[Sect.~9.3]{AhujaMagnantiOrlin}, \cite[Sect.~8.2]{Schrijver2003combinatorial}. 

A \defn{zonotope} is a polytope obtained as a Minkowski sum of segments. Alternatively, it is an affine projection of a cube. Combinatorial types of zonotopes are in bijection to (reorientation classes of) realizable oriented matroids since the normal fans of zonotopes are (real) hyperplane arrangements~\cite[Sect.~2.2]{OMbook}. 

In this paper we call \defn{zonotropes} the polytropes that are zonotopes, and show that: 

\begin{theorem-intro}
\label{thm:zonotropes-are-outerplanar}
The oriented matroids of zonotropes are exactly the graphical matroids of outerplanar graphs.
\end{theorem-intro}

Here, a matroid of rank $n-1$ is \defn{graphical} if it can be realized by a subset $E$ of the vectors $A_{n-1}:= \{e_i-e_j: i,j\in [n]\}$ (the root system of type $A_{n-1}$. Graphical matroids are regular, hence each corresponds to a unique, modulo reorientation, oriented matroid. A graph $([n], E)$ (or its matroid) is \defn{outerplanar} if it can be drawn in a disc with all vertices in the boundary. Outerplanar graphs are characterized as the graphs containing neither $K_{2,3}$ nor $K_4$ as a minor~\cite{ChartrandHarary1967} and as the subgraphs of triangulations of a convex $n$-gon. They are also the dual graphs of \defn{apex-trees}, by which we mean (perhaps non-simple) graphs with a distinguished vertex contained in every cycle; i.e. graphs in which the removal of a certain vertex leaves a forest.

Observe that in  the previous paragraphs the root system $A_{n-1}$ appears in two different ways, first as the possible facet normals of arbitrary polytropes and then as the set of possible generators (that is, edge directions) of graphical zonotopes. Polytopes with edge directions in $A_{n-1}$ are called \defn{generalized permutahedra}~\cite{Postnikov2009} and are closely related to \defn{polymatroids}~\cite{Edmonds1970}; polytopes that are simultaneously generalized permutahedra and alcoved are called \defn{polypositroids} in \cite{LaPo-polyposi}. Hence, Theorem~\ref{thm:zonotropes-are-outerplanar} has the following consequence:

\begin{corollary*}
The following properties are equivalent for a zonotope:
\begin{enumerate}
\item Polytropal (i.e., alcoved).
\item Polypositroidal (i.e., alcoved and generalized permutahedron).
\item Graphical outerplanar.
\end{enumerate}
\end{corollary*}

It is also interesting to point out that matroids of outerplanar graphs coincide with the graphical matroids that are \defn{pure} in the sense of Galashin and Postnikov~\cite[Theorem 5.5]{GalashinPostnikov2023}. That paper makes heavy use of the zonotopes associated to the (oriented) matroids under study, but does not make the connection between graphical pure zonotopes and  alcoved ones.

Out proof of Theorem~\ref{thm:zonotropes-are-outerplanar} is based in the relation between polytropes, weighted digraphs, and distance functions $d:[n]^2 \to \R$ satisfying the directed triangle inequality $d(i,j)+d(j,k) \le d(i,k)$. Such distance functions coincide with the support functions of polytropes. They may in principle not be symmetric, but the ones corresponding to zonotopes centered at the origin obviously are.
In fact, we prove the following more precise version of Theorem~\ref{thm:zonotropes-are-outerplanar}.

\begin{theorem-intro}
\label{thm:main}
Let $d:{[n]^2} \to \R$ be symmetric and satisfy the directed triangle inequality. Then, the following conditions are equivalent:
\begin{enumerate}
\item The polytrope $\{(x_1,\dots, x_n): |x_i-x_j| \le d(i,j)\}$ is a zonotope. 
\item  $d$ is the metric associated to a tree with $n$ sites.
\item  $d$ satisfies Buneman's \emph{four-point condition}:
\[
  d(i,i')+d(j,j') \leq \max\left( d(i,j)+d(i',j'), d(i,j')+d(i',j)\right), \  \forall i,i',j,j'\in [n].
\]
\end{enumerate}
\end{theorem-intro}

Here, a metric tree is a tree with lengths assigned to its edges and labels assigned to some of its nodes, perhaps with repetition (the sites). The metric tree has an associated metric in which $d(i,j)$ equals the total length of the unique path between sites $i$ and $j$. In addition to Theorem~\ref{thm:main}, we show that the tree associated to a tree-metric $d$, considered as a topological graph by gluing segments of the appropriate lengths, is naturally embedded in the corresponding zonotope. The embedding sends sites of the tree to the (tropically) extremal points of the zonotope.

\subsubsection*{Acknowledgement}
We thank Spencer Backman and Michael Joswig for useful comments on this work, particularly for several pointers to the literature.
\subsubsection*{AI statement}
No LLM was used for conducting this research.

\section{Weighted digraphs, polytropes and tree metrics}

\subsection{Polytropes as weighted digraph polytopes}
\label{ssec:weighted distance polyhedron}

%\begin{definition} 
  Partially following Joswig~\cite{Joswig-etc} we call  \defn{tropical projective torus} the quotient $\R^n/\R\dsone$. 
  We denote it $\T^{n-1}$.%
  \footnote{Joswig denotes $\T^{n-1}$ the compactification of $\R^{n}/\R\dsone$ obtained by allowing a proper subset of the coordinates to be equal to $\infty$. We do not need $\infty$ coordinates in this paper.}
  A point in $\T^{n-1}$ has $n$ coordinates.
%\end{definition}

Polytropes were defined in \cite{JoswigKulas} as the subsets of $\T^{n-1}$ that are the convex hull of finitely many points both in the usual sense (that is, they are \defn{polytopes}) and in the tropical sense. 
It was shown there that they coincide with the following class of polytopes:

\begin{definition}
  A \defn{polytrope} is a polytope in $\T^{n-1}$ defined by inequalities $x_j-x_i\leq c_{ij}$, for a family $\{c_{ij}\}_{i,j\in [n]}$ of right-hand 
  sides. Note that these inequalities are well defined in $\T^{n-1}$ since $\R\dsone$ is in the kernel of all the functions $x_j-x_i$.
\end{definition}

\begin{remark}
  The set $\{e_j-e_i: i,j\in [n], i\ne j\}$ is the root system of type $A_{n-1}$; hence, a (full-dimensional) polytrope is the same as a polytope whose facet normals lie in $A_{n-1}$. 
  Such polytopes have been studied in different contexts under different names. 
  Most notably, they are the \defn{alcoved polytopes of type A}, as introduced in~\cite{LaPo-alcovedI}.%
  \footnote{Although the original definition in \cite{LaPo-alcovedI} requires the right-hand sides $c_{ij}$ of an alcoved polytope to be integers, that requirement was dropped in later papers on the topic. See e.g., \cite{LaPo-polyposi}. Another difference between our treatment and the one in \cite{LaPo-alcovedI} is that there alcoved polytopes are considered to lie in an affine hyperplane of the form $\{\sum_i x_i =k\}$, $k\in \R$; in our setting that hyperplane is just a way of selecting one representative for each equivalence class in  $\T^{n-1}:= \R^n/\R\dsone$.}
\end{remark}

Polytropes are closely related to weighted digraphs, as pointed out, e.g., in \cite[Section 3.4]{Joswig-etc} (see also \cite[Observation 6.35]{Joswig-etc}). 
A \defn{digraph} $\graph=(N, A)$ is a set $N$ of nodes%
\footnote{We use `nodes' for the vertices of a graph in order to reserve `vertices' for those of a polytope or polyhedron.} 
together with a subset $A\subseteq\{(i,j): i,j\in N, i\ne j\}$ of ordered pairs of (distinct) nodes, that we call \defn{arcs}. 
A weighted digraph is a digraph together with a \defn{weight function} $c: A \to \R$. 
By a \defn{cycle}, \defn{path} or \defn{walk} in a digraph we always mean a directed one unless explicitly said otherwise. 
The \defn{weight} of a cycle or path is the sum of weights of its arcs, and a cycle is called \defn{positive} (resp. \defn{negative}) if it has \defn{positive} (resp. \defn{negative}) weight. 

The family $\{c_{ij}: {i,j\in N}, i\ne j \}$ of right-hand sides defining a polytrope  can naturally be regarded as a weight function on the complete bidirected digraph $([n+1], \{ (i,j)\in [n] : i\ne j\})$.
 Conversely, any weighted digraph $\graph=([n], A, c)$ defines a (possibly unbounded or empty) polytrope, namely the polyhedron
\[
  \poly_{A,c}:=\{ x \in \T^{n-1} : x_j - x_i \le c_{i,j}, \quad \forall \ (i,j) \in A\}.
\]

\begin{remark}
The polyhedron $\poly_{A,c}$ is the feasible region of the dual of the linear program formulation of the shortest paths problem. Therefore, the length of the shortest path from $i$ to $j$ in $\graph$ equals $\max \{x_j-x_i: x\in \poly_{A,c}\}$.
Points in the polytrope correspond to feasible potentials in the weighted digraph (see, e.g., see \cite[Property 9.2]{AhujaMagnantiOrlin}, or \cite[Section 8.2]{Schrijver2003combinatorial}). Indeed, a \defn{potential} is defined as an element of $\R^{|N|}$ and a \defn{feasible potential} is one satisfying the  inequalities that define $\poly_{A,c}$.
\end{remark}

The polyhedron $\poly_{A,c}$ has an associated  \defn{distance function}
\[
  d_{A,c}(i,j):= \inf \{\text{weight}(\Gamma)  : \text{  $\Gamma$  a walk from $i$ to $j$}\}, \quad i,j\in N.
\]
We write $d_{A,c}(i,j)$ as an infimum because, if $\graph$ has a cycle of negative length then $d_{A,c}(i,j) = -\infty$ for all nodes along the cycle. If there is no path from $i$ to $j$ then $d_{A,c}(i,j) = +\infty$. 

  Recall that the \defn{support function} of a convex body $C$ in a real vector space $V$ is the map $V^*\to \R$ given by $f \mapsto \max_{x \in C} f(x)$. 
  If $C$ is  defined by finitely many inequalities (i.e., if $C$ is a polyhedron) then the whole support function can be recovered, by linearity on each normal cone of $C$, from its values at the functionals used in the defining inequalities. 
  In particular, if $\poly$ is a polytrope we can call \defn{support function of $\poly$} the function $(i,j) \to \max_{x \in \poly} (x_j-x_i)$.

We here collect some basic facts of weighted digraphs and their polyehdra. See, e.g.,~\cite[Lemmas 3.23 and 3.29]{Joswig-etc} for details.

\begin{lemma}
\label{lemma:distance_polyhedron}
Let $\graph=(N, A)$ be a digraph with weight function $(c_{i,j})_{i,j\in N}$ and let $d_{A,c}: N^2 \to \R$ be its associated distance function. Then:
\begin{enumerate}
  \item $d_{A,c}$ satisfies the directed triangle inequality%
    \label{eq:tri-inequality}
  \begin{align*}
    \forall i,j,k \in [n] \quad \quad d_{A,c}(i,j) \le  d_{A,c}(i,k) + d_{A,c}(k,j).
  \end{align*}
  \item $d_{A,c} = c$ if, and only if, $c$ itself satisfies the generalized triangle inequality
  $c_{i_0, i_k}\le  \sum_{j=1}^k c_{i_{j-1},i_j}$.
  \item $\poly_{A,c}$ is not empty and bounded if and only if $\graph$ has no negative cycle and is strongly connected. 
  \end{enumerate}
  Assuming $\poly_{A,c}$  non-empty and bounded:
  \begin{enumerate}
    \item[(4)] $d_{A,c}$ equals the support function of $\poly_{A,c}$.
    \item[(5)] $\poly_{A,c}$ is full-dimensional if and only if every cycle is strictly positive.
  \end{enumerate}
\end{lemma}

%\begin{ignore}
\begin{proof}
Part (1) follows from the fact that concatenation of paths from $i$ to $j$ and from $j$ to $k$ gives a path from $i$ to $k$. For part (2), observe that a path from $i$ to $j$ h
as weight strictly smaller than $c_{i,j}$ if and only if the triangle inequality for $c$ is violated on that path. 

In part (3):
\begin{itemize}
\item Strong connectedness is equivalent to  $d_{A,c}(i,j)<+\infty$ for all $i$ and clearly implies boundedness. Conversely, if $\graph$ is not strongly connected let $S\subsetneq N$ be a strong component that is a sink (we can get to it but not leave from it). Then, the indicator vector $\dsone_S$ lies in the recession cone of $\poly_{A,c}$.
\item Absence of negative cycles is equivalent to $d_{A,c}(i,j)>-\infty$ for all $i,j$, and is clearly neccesary for non-emptyness. Conversely, assuming $d_{A,c}(i,j)>-\infty$ for all $i,j$ choose an $i\in N$ and consider the point $P^{(i)}$ defined by
$P^{(i)}_j = d_{A,c}(i,j)$,  $j\in N$.
This point is in $\poly_{A,c}$ since:
  \[
    P^{(i)}_k-P^{(i)}_j = d_{A,c}(i,k) - d_{A,c}(i,j) \le d_{A,c}(j,k) \le c_{j,k} \quad \forall (j,k)\in A.
  \]
\end{itemize}

For part (4), that the support function of $\poly_{A,c}$ at $(j,k)$ is bounded above by $d_{A,c}(j,j)$ is trivial if $(j,k)\in A$ and it follows from the triangle inequality if not. Boundedness from below follows from the same point $P^{(i)}$ used to proved non-emptiness, taking $i=j$.

For part (5), if all cycles are strictly positive then part (3) still applies to $\poly_{A,c-\epsilon}$ for a sufficiently small $\epsilon>0$. Since $\poly_{A,c-\epsilon}$ is contained in the interior of $\poly_{A,c}$, the latter is full-dimenisonal. 
Conversely, if we add the inequalities $x_j-x_i \le c_{i,j}$ for a cycle $\Gamma$ of zero weight we obtain the inequality $0 \le 0$, implying that all the inequalities along the cycle are equalities and $\poly_{A,c-\epsilon}$ lies in the affine subspace $\{x_j-x_i = c_{i,j} : (i,j) \in \Gamma\}$.
\end{proof}
%\end{ignore}

\begin{remark}
  For each $(i,j)$, $d_\graph(i,j)$ is the minimum weight of a directed path from $i$ to $j$. 
  As such, the Floyd-Warshall algorithm computes the whole $d_\graph$ in time $O(|N|^3)$. 
  The algorithm detects along the way emptiness of the polyhedron, in which case it finishes, or absence of paths from $i$ to $j$, in which case $d_\graph(i,j)$ is declared to be $+\infty$. 
  Bellman-Ford computes individual rows or columns of $d_\graph$ in time $O(|N|\,|A|)$. 
\end{remark}

%\begin{remark}
 The points $P^{(i)}$ used to prove non-emptyness and tightness in~\cref{lemma:distance_polyhedron} are the (tropically) extremal points of $\poly_{A,c}$. We call them min-vertices since $\poly_{A,c}$ equals their $(\min,+)$ convex hull.
%\end{remark}

\begin{example}
\label{ex:hexagon}
Consider the following weight matrices $d\in \R^{3\times 3}$:
\[
d_1=
\begin{pmatrix}
0&2&4\\
3&0&4\\
4&3&0\\
\end{pmatrix}
\qquad
d_2=
\begin{pmatrix}
0&2&4\\
2&0&3\\
4&3&0\\
\end{pmatrix}
\]
They satisfy the triangle inequality, so they are the support functions of  corresponding polytropes $\poly_{A,d_1}$ and $\poly_{A,d_2}$, with $A=[3]^2$, depicted in Figure~\ref{fig:hexagon-eqs}. The three marked vertices have as coordinates the rows of $d_i$ and are the \emph{min-vertices} of $\poly_{A,d_i}$. 
The coordinates of the other three vertices are the columns of $d$ with their sign changed. Such vertices are the \emph{max-vertices}.
\begin{figure}[htb]
\centerline{
\includegraphics[width=0.4\linewidth]{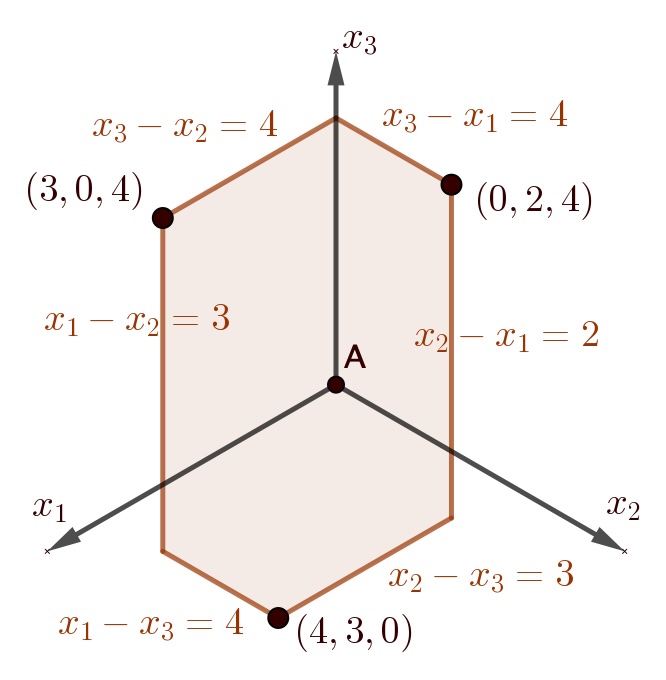}\qquad
\includegraphics[width=0.45\linewidth]{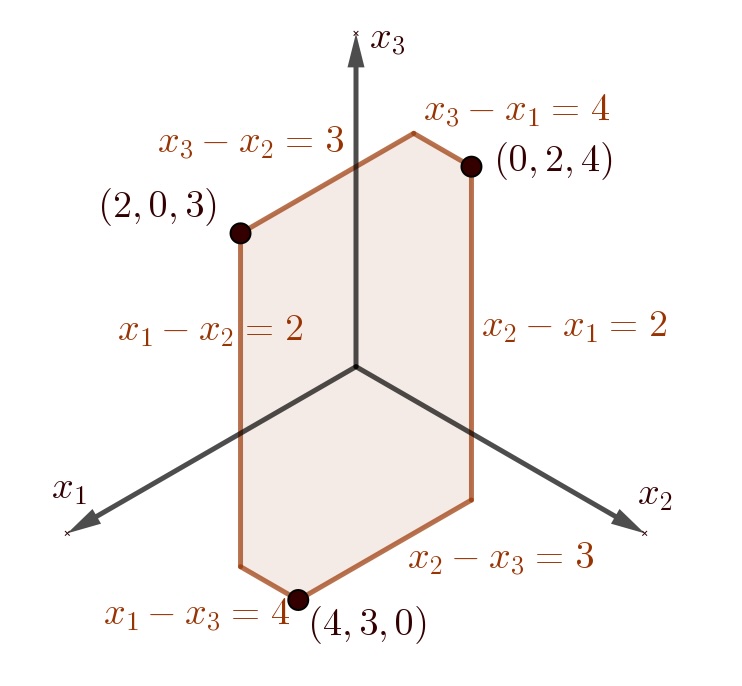}
}
\caption{The weighted distance polytrope of Example~\ref{ex:hexagon}. The ``coordinate axes'' are the rays $\R_{\ge 0} e_i$ in $\T^2$. The picture shows the facet defining (in)equalities and the min-vertices.}
\label{fig:hexagon-eqs}
\end{figure}
\end{example}

In the sequel we  assume that our digraphs $\graph$ are strongly connected and have no negative cycles. 

\begin{remark}
The triangle inequality for the support function $d_{A,c}$ implies that $\dszero$-symmetric polytropes are the ones whose support function is a metric on $[n]$. Such polytopes are sometimes called \defn{Lipschitz polytopes} and are dual to the Kantorovich-Rubinstein polytopes or \defn{Wasserstein polytopes}, studied in connection to optimal transport~\cite{Delucchi_et_al, Vershik2015}.
\end{remark}

One crucial property of polytropes is that its edges lie in very specific directions, corresponding to splits. By a \defn{split} of the set $[n]$ we mean an unordered pair of sets $\{S,T\}$ with $ \emptyset \subsetneq S\subsetneq [n]$ and $T=[n]\setminus S$.
The \defn{indicator vector} of a subset $S\subset [n]$ is the vector $\dsone_S\in \R^{n}$ whose $i$-th coordinate equals $1$ if $i\in S$ and $0$ otherwise. 
Since $\dsone_{S}=\dsone-\dsone_{[n]\setminus S}=-\dsone_{T}$ (in $\T^{n-1}$), we can call it the indicator vector \emph{of the split} $\{S, T\}$.

\begin{lemma}
\label{lem:edges}
Every edge of a polytrope is parallel to the characteristic vector of a (unique) split.
\end{lemma}

\begin{proof}
Let $p$ and $q$ be the end-points of an edge.
Since the edge has a normal cone of codimension one, there are $n-1$ independent inequalities of the form $x_j -x_i \le c_{ij}$ that are met with equality on it. That is, the vector $q-p$ satisfies $x_j -x_i = 0$ for these $n-1$ pairs $(i,j)$. For the equations to be independent we need the corresponding $(i,j)$ not to form any (undirected) cycle. Hence, these equalities group the $n$ variables of $q-p$ in two connected components, and all coordinates in each component have the same value. By scaling the edge we can assume these values to be $0$ and $1$.

The split is unique since the vectors of different splits are not parallel to one another.
\end{proof}

Hence, every edge $[p,q]$ of a polytrope has an associated split $(S,T)$. We call \defn{length} of $[p,q]$ half of the difference (in absolute value) of the two values of coordinates in $q-p$. Equivalently, the length is the unique scalar $\lambda$ such that $p-q= \pm 2 \lambda\, \dsone_S$.%
\footnote{
This definition of length agrees with the tropical distance $\dist_{\T^{n-1}}(p,q)$
between $p$ and $q$, as defined in Section~\ref{sec:combinatorics}.
}

\medskip

It will be convenient to give ourselves some extra freedom and consider as variables for our polytropes only some of the vertices of the defining graphs.
The following definition captures this:

\begin{definition}[Labeled graphs]
  A \defn{labeled weighted digraph} with $n$ \defn{sites} 
is a strongly connected weighted digraph $(N, A)$ together with: a weight function $w:N\to \R$ producing no negative cycles; and a \defn{labelling} map $s: [n]\to N$ (the \defn{sites}).

To a labeled weighted digraph $\graph =(N,A,w,s)$ with $n$ sites we associate the \defn{distance function}
\[
  d_\graph(i,j):= \inf \{\text{weight}(\Gamma)  : \text{  $\Gamma$  a walk from $s(i)$ to $s(j)$}\}, \quad i,j\in [n],
\]
which equals the support function of the associated \defn{distance polyhedron}
\[
  \poly_\graph := \{ x \in \T^{n-1} : x_{j} - x_{i} \le d_\graph(i,j) \ \forall i,j\in [n]\}.
\]
\end{definition}

Observe that the distance function and  polyhedron $d_\graph$ and $\poly_\graph$ are the restriction to $[n]$ and the projection onto $\R^{[n]}$ of the $d_{A,w}$ and $\poly_{A,w}$ defined above. In particular, they still satisfy all the properties from Lemma~\ref{lemma:distance_polyhedron}.

\begin{example}
Suppose that  $\graph$ has a single edge but arbitrarily many sites. Let $S, T\subset [n]$ be the sets of sites at one and the other node of $\graph$, and $w$ the length of the edge in $\graph$.  Then, $\poly_\graph$ equals the segment $[p,q]$ with $p=w \dsone_S$ and $q=w \dsone_T$ and $p-q=w\dsone_S -w\dsone_T =2w\dsone_S $,  so the length of $[p,q]$ (as defined above) equals $w$, as expected.
\end{example}

Allowing for some nodes of $\graph$ to be unlabeled does not produce additional polytropes, since every projection of a polytrope along coordinate directions is a polytrope. But it is meaningful if we restrict our study to subclasses of graphs, such as the undirected trees that we study in the next section.

\subsection{Metric trees and their tree metrics}
\label{ssec:metric trees}

In this section we summarize known results on metric trees and tree metrics. These follow the foundational article by Buneman~\cite{Buneman}.

\begin{definition}
  A \defn{metric tree} on $n$ \defn{sites} is a tuple $(N,E,w,s)$ where:
    \begin{itemize}
    \item $\tree=(N,E)$ is an undirected tree with nodes $N$ and edges $E$.
    \item $w: E \to \R_{>0}$ is a positive weight function on its edges.
    \item $s: [n] \to N$ is a labelling of some vertices of $\tree$. The labelling does not need to be injective, but is required to cover all nodes of degree $1$ or $2$.
  \end{itemize}
\end{definition}

A metric tree is nothing but a special case of labelled weighted digraph:

\begin{proposition}
  Consider a labeled weighted digraph $\graph$ such that:
  \begin{itemize}
    \item The underlying undirected graph is a tree $\tree$ and $\graph$ has all arcs repeated in both directions and with the same, positive, weight.    
    \item $s(N)$ contains all nodes of $\tree$ of degree one or two.
  \end{itemize}
  Then, $\tree$ with the given weights and labeling is a metric tree. 
  Conversely, a metric tree uniquely defines a labeled weighted graph with the above properties.
\end{proposition}

In particular, $\tree$ induces a distance function $d_\tree:[n]^2\rightarrow \R_{\geq 0}$, where $d_\tree(i,j)$ equals the weight of the unique path between sites $i$ and $j$. Besides satisfying the triangle inequality, $d_\tree$ is symmetric. It may however have $d_\tree(i,j)=0$ with $i\ne j$,% 
\footnote{This happens if and only if $s(i)=s(j)$.}
so it is a \defn{pseudometric} rather than a metric.

\begin{definition}
  We say that a pseudometric $d$ over $[n]$ is a \defn{tree metric} if it equals the pseudometric of some metric tree.
\end{definition}

In the literature edges of a metric tree are sometimes allowed to have zero weight or distinct labels are forbidden to be placed on the same node.
The definition we have chosen is the one that more closely relates to splits, in the following sense.
Every edge $e$ of a tree $\tree$ induces a split of the nodes of $\tree$: two nodes are in the same side of the split if the unique path between the nodes does not use $e$. 
Our definition of metric tree implies that every edge induces also a split of the sites%
\footnote{This would not be true if a leaf of the tree is unlabeled.}, different edges produce different splits,\footnote{This would not be true if a degree-two node of the tree is unlabeled.} and splits come with positive weights.\footnote{The weights of their corresponding edges.}

Conversely, knowing the splits of a metric tree and their weights is enough to recover the tree itself, so we can think of a metric tree as a collection of positively-weighted splits of sites. 
This is in fact the point of view taken by Buneman~\cite{Buneman}, who found the following  simple characterization of what families of splits correspond to trees.
More recent proofs of it can be found in \cite[Theorem 3.1.4]{SempleSteel}, \cite[Theorem 2.34]{PacStu} or \cite[Lemma 10.42 and Problem 10.96]{Joswig-etc}.

\begin{definition}
  Two splits $\{S_1,T_1\}, \{S_2,T_2\}$ of $[n]$ are \defn{compatible} if one of the pairwise intersections $S_1\cap S_2$, $S_1\cap T_2$, $T_1\cap S_2$, $T_1\cap T_2$ is empty.
\end{definition}

\begin{theorem}[Splits-Equivalence Theorem, {\cite[Lemma 3]{Buneman}}]
\label{thm:partitions}
  A family of splits of $[n]$ is induced by the edges of a metric tree if and only if the splits are pairwise compatible.
\end{theorem}

The following two remarkable results of Buneman characterize tree metrics and show how to recover the weights of a metric tree from its tree metric.

\begin{theorem}[{\cite[Theorem 1]{Buneman}}]
\label{thm:buneman}
  Let $d$ be a pseudometric over $[n]$. For each split $\{S,T\}$ of $[n]$ consider the value:
  \[
    \mu_{\{S_,T\}} = \frac{1}{2} 
    \min_{\substack{i,i' \in S \\ j,j' \in T}} 
    \left(d(i,j) + d(i',j') - d(i,i') - d(j,j')\right)
  \]
  
  If $d$ is a tree metric then there is a unique  tree $\tree$ such that $d_\tree=d$. It is the tree defined by splits $\{S,T\}$ such that $\mu_{\{S,T\}}$ is positive, and each split $\{S,T\}$ is assigned $\mu_{\{S,T\}}$ as its weight.
\end{theorem}

\begin{theorem}[{\cite[Theorem 2]{Buneman}}]
\label{thm:fourpoint}
  Let $d$ be a pseudometric. Then $d$ is a tree metric if and only if it satisfies the \defn{four-point condition}:
  \[
  d(i,i')+d(j,j') \leq \max\left( d(i,j)+d(i',j'), d(i,j')+d(i',j)\right),
  \]
  for all $i,i',j,j'\in [n]$.
\end{theorem}

Putting together Theorems~\ref{thm:partitions} and~\ref{thm:fourpoint} we have that

\begin{corollary}
\label{coro:partitions}
The space of metric trees is in bijection with the space of positively-weighted collections of compatible splits of $[n]$, and  with the space of tree metrics.
\end{corollary}

We can regard Theorems~\ref{thm:partitions} and~\ref{thm:fourpoint} as embedding the space of metric trees on $n$ sites in $\R^{2^{[n-1]}}$ and in $\R^{\binom{n}{2}}$ respectively:
\begin{itemize}
  \item In the first embedding, each collection $\mathcal F$ of weighted splits is considered a vector in $\R^{2^{[n-1]}}$, taking the coordinate of each set $S\in 2^{[n-1]}]$ to be the weight of the split $\{S, [n]\setminus S\}$ (with zeros for the coordinates of splits not used in $\mathcal F$). 
    In this perspective, metric trees form the union of a certain set  of nonnegative orthants in $\R^{2^{[n-1]}}$.
  \item In the second embedding, each tree metric is considered a vector in $\R^{\binom{n}{2}}$. 
    Metric trees are the feasible solutions of all the four-point inequalities. 
    This space is a (non-convex) cone with the structure of a simplicial fan whose rays correspond to individual splits.
    All maximal convex cones have dimension $2n+1$ and the number of them is $(2n-1)!!$ (see \cite[Proposition 2.36]{PacStu}).
    Since the four-point conditions are nothing but the tropicalization of the three-term Grassmann-Pl\"ucker relations, this space is the \defn{tropical Grassmannian} $\text{TGr}(2,n)$. See~\cite[Section 10.5]{Joswig-etc} for more details on this.
\end{itemize}
Theorem~\ref{thm:buneman} maps each vector in the first description to the corresponding vector in the second. 
The inverse map is straightforward: if we are given a metric tree as a family of positively-weighted splits (that is, as a vector $v$ in $\R_{\ge 0}^{2^{[n-1]}}$) the corresponding tree metric can be recovered as
\begin{align}
\forall i,j\in [n], \quad d(i,j)= \sum_{|S\cap \{i,j\}|=1} v_{S}.
\label{eq:split-to-metric}
\end{align}
Observe that this map is just  a linear map $\R^{2^{[n-1]}} \to \R^{\binom{n}{2}}$, (restricted to positively-weighted compatible families of splits).

\section{The space of zonotropes is the space of trees}

\subsection{Zonotropes and their metric trees}
\label{ssec:tree-to-zono}

Recall that the Minkowski sum of convex bodies $C_1,\dots,C_k$ is the convex body
  \[
    C_1+\dots+C_k :=\{p_1+\dots + p_k \in \T^{n-1}: p_j \in C_j, \ j=1,\dots,k\}.
  \]
One fundamental property of Minkowski sums is that the support function of a sum equals the sum of support functions. That is, for every linear functional $f: \T^{n-1} \to \R$ we have
\begin{align}
  \max \Big \{ f(x): x\in \sum_{j=1}^k C_j \Big\} = \sum_{j=1}^k \max \Big \{ f(x): x\in  C_j \Big\}.
  \label{eq:support}
\end{align}

This has the following immediate consequence:
\begin{proposition}
  \label{prop:mink-support}
  Let $\graph_1=(N,A,w_1,s)$ and $\graph_2=(N,A,w_2,s)$ be the same digraph with the same labelings but with different weights.
  Consider the sum $\graph=(N,A,w_1+w_2,s)$. 
  If $\poly_{\graph_1}$ and $\poly_{\graph_2}$ are non-emty then so is $\poly_\graph$ and 
  \[
    d_\graph = d_{\graph_1}+ d_{\graph_2}.
  \]
\end{proposition}

\begin{definition}
  A \defn{zonotope} is a Minkowski sum of segments. A \defn{zonotrope} is a zonotope that is also a polytrope.
\end{definition}

\begin{corollary}
  \label{coro:mink-support}
  Let $\zono$ a zonotope represented as the Minkowski sum of certain segments $[p_k,q_k]$, $k=1,\dots, \ell$ and let $d_\zono(f)$ denote its support function at $f$, for each linear function $f$.
  Then, 
  \[
  d_\zono(f) = \sum_{i=1}^k \max\{f(q_i) , f(p_i)\}.
  \]
  Hence,
  \[
  d_\zono(f) + d_\zono(-f) = \max_{x\in \zono} f(x) - \min_{x\in \zono} f(x) = \sum_{i=1}^k |f(q_i) - f(p_i)|.
  \]
\end{corollary}

\begin{proof}
  The first equation is a special case of~\eqref{eq:support}. 
  In the second, the left-hand side is the sum of the support function of $\zono$ evaluated at $f$ and $-f$. The right-hand side is the sum of the same evaluations over the individual generators.
\end{proof}

To connect metric trees to zonotopes, Buneman's description of a metric tree via its collection of (compatible, positively-weighted) splits is very convenient.
Let us look first at the case of a single split.

\begin{lemma}
\label{lem:1split}
  Let $\tree$ be the metric tree with a single split $\{S, T\}$, with weight $w$. 
  Then, the distance polyhedron of $\tree$ is the segment  $[w \dsone_{S}, w \dsone_{T}]$. Its inequality description is
  \[
    \forall i,j \in [n], \quad x_i - x_j \le 
    \begin{cases}
      w & \text{if } |S \cap \{i,j\}| = 1,\\
      0 & \text{otherwise } \\
    \end{cases}
  \]
\end{lemma}

\begin{proof}
The length of a shortest path from $i$ to $j$ is zero if they are on the same side of the split and $w$ otherwise. 
\end{proof}

Proposition~\ref{prop:mink-support} now implies:

\begin{corollary}
\label{coro:trees-are-zono}
  Let $\tree$ be the metric tree with splits $\{S_k, T_k\}$, each with weight $w_k$, for $k=1,\dots, \ell$. 
  Then, the distance polyhedron of $\tree$ is the zonotrope given as the Minkowski sum of the segments $[w_k \dsone_{S_k}, w_k \dsone_{T_k}]$, for $k=1,\dots, \ell$.
  Its inequality description is
  \[
    \{x\in \T^{n-1} : x_i -x_j \le d_\tree(i,j), \forall i,j \in [n]\}.
  \]
\end{corollary}

\begin{proof}
For each edge (or split) $k$ in $\tree$ consider the ``elementary weight function'' giving weight $w_k$ to that edge and weight zero to the rest. 
Contracting edges of weight zero does not affect the weight of paths, so the polytrope associated to this elementary weight is the same as the one associated to the single split, as derived in Lemma~\ref{lem:1split}. 
With this, the statement follows by iterating Proposition~\ref{prop:mink-support}.
\end{proof}

Corollary~\ref{coro:trees-are-zono} gives a map from metric trees to zonotropes. 
Our next task is to show  that this map is a bijection onto the set of \emph{$\dszero$-symmetric} zonotopes. Here a convex body $C$ is called \defn{$\dszero$-symmetric} if $C=-C$ or, equivalently, if its support function is symmetric (values at $f$ and $-f$ coincide). Clearly, the zonotropes we have constructed from trees have this property.

We will use the following well-known fact about zonotopes.

\begin{lemma}
\label{lem:zonotope-faces}
  Let $V=\{v_1, \dots, v_k\}$ be \emph{vectors} parallel respectively to the $k$ segments generating a zonotope $\zono$. Then, 
  \begin{enumerate}
    \item The collection of \defn{flats} (that is, linear subspaces) generated by subsets of $V$ is the same as the collection of flats parallel to faces of $\zono$. (By the flat \emph{parallel to a face} $F$ we mean the one generated by $F-F$).
    \item All faces with the same parallel flat are translated from one another.
  \end{enumerate}
\end{lemma}

As a particular case of this lemma, every edge of a zonotope is parallel to a generator, and all edges parallel to one another have the same length. In the case of a zonotrope these two properties imply that for each generator we have an associated split (Lemma~\ref{lem:edges}) and the split comes with a well-defined positive weight, the length of its corresponding parallel class of edges.

\begin{lemma}
\label{lem:obstruction2}
  The splits associated to the generators of a zonotrope are compatible.
\end{lemma}

\begin{proof}
  Let $\zono$ denote our zonotrope, and consider two generators, with splits $(S_1,T_1)$ and $(S_2,T_2)$. That is, the corresponding edges of $\zono$ are parallel to the split vectors $\dsone_{S_1}$ and $\dsone_{S_2}$. Suppose, to seek a contradiction, that the four intersections  $S_1\cap S_2$, $S_1\cap T_2$, $T_1\cap S_2$ and $T_1\cap T_2$ are non empty. 
  Clearly, no $i$ can be in two of these intersections. Hence, there are four distinct coordinates each of which is respectively contained in one different intersection. 
  Restricted to these four coordinates (and modulo a permutation of them) we have that
  \[
  \dsone_{S_1}= (1, 1, 0, 0), \quad
  \dsone_{S_2}= (1, 0, 1, 0), \quad
  \dsone_{T_1}= (0, 0, 1, 1), \quad
  \dsone_{T_2}= (0, 1, 0, 1).
  \]

  Forgetting coordinates in a zonotrope results in a a zonotrope
  (because projecting a zonotope gives a zonotope, and forgetting coordinates in a polytrope gives a polytrope, e.g., by Fourier-Motzkin elimination).
  Hence, there should be a $3$-dimensional zonotrope $\zono'$ in $\T^3$ with two edges parallel to $(0,0,1,1)$ and $(0,1,0,1)$. 
  By Lemma~\ref{lem:zonotope-faces} $\zono'$ should have a facet parallel to the linear span of $(0,0,1,1)$ and $(0,1,0,1)$. 
  The normal to that facet must then be proportional to $(1,-1,-1,1)$ since it must be orthogonal to $(0,0,1,1)$, $(0,1,0,1)$ and also to $\dsone=(1,1,1,1)$. But $(1,-1,-1,1)$ is not among the possible normals to facets of a zonotrope, a contradiction.
\end{proof}

This implies our main result Theorem~\ref{thm:main}:

\begin{theorem}
\label{thm:zonos-are-trees}
The map of Corollary~\ref{coro:trees-are-zono} is a bijection between metric trees on $[n]$ sites and the zonotropes in $\T^{n-1}$ centered at the origin. The map sends:
\begin{enumerate}
\item The family of positively-weighted splits of the tree, to the directions and lengths of generators in the zonotope.
\item The tree metric of the tree, to the support function of the zonotrope.
\end{enumerate}
\end{theorem}

\begin{proof}
That the map has the listed properties is part of the content of Corollary~\ref{coro:trees-are-zono}. That it is injective is obvious, since zonotopes with different edge directions, or with the same directions but different lengths, cannot coincide.%

To show surjectivity let $\zono$ be a zonotrope centered at the origin, and let $[p_1,q_1]$, \dots, $[p_\ell,q_\ell]$ be its generators. By Lemma~\ref{lem:edges} for each generator we have a $T_k\subset [n]$ and a number $w_k \in\R_{>0}$ such that
\[
q_k-p_k = 2 w_k \dsone_{T_k}.
\]
We want to show that $\zono$ coincides with the zonotope $\zono'$ with generators $[w_k\dsone_{S_k}, w_k\dsone_{T_k}]$, where $S_k := [n] \setminus T_k$. To prove this, we show that $\zono$ and $\zono'$ have the same support functions.

The value of the support function of $\zono'$ in the direction $(i,j)$ is
\[
\sum_{|\{i,j\} \cap T_k|=1}  w_k.
\]

To compute the support function of $\zono$ we use that $\zono$ is $\dszero$-symmetric, which implies that the values of the support function in directions $(i,j)$ and $(j,i)$ are equal to one another. By Corollary~\ref{coro:mink-support} they are also equal to half of
\[
\sum_{k=1}^\ell |(x_j-x_i) \cdot (q_k-p_k)|=
\sum_{k=1}^\ell |(x_j-x_i) \cdot 2w_k \dsone_{T_k} |=
\sum_{|\{i,j\} \cap T_k|=1} 2w_k .
\qedhere
\]
\end{proof}

\subsection{Combinatorics of zonotropes}
\label{sec:combinatorics}

In this section we look at the combinatorics of zonotropes, aiming at the proof of Theorem~\ref{thm:zonotropes-are-outerplanar}. We first recall some well-known facts about the combinatorics of arbitrary zonotopes.

Let $\zono\subset \R^n$ be the zonotope generated by a certain set of segments $[p_i,q_i]$, ${i=1},\dots,\ell$. It is  convenient to choose an arbitrary orientation of each segment or, equivalently, to consider their associated vectors $v_i:= q_i-p_i$ rather than the segments themselves. The set of vectors $V= \{v_i\}_{i=1}^n$ defines an oriented matroid $\matr_V$ that can be expressed (among other ways) in terms of the following information. In all cases a \defn{sign vector} on the set $[n]$ is a map $C: [n] \to \{-1,0,1\}$ or, equivalently, a pair $(C^-, C^+)$ of disjoint subsets of $[n]$. The translation between these two points of view is $C^-:=C^{-1}(-1)$ and $C^+:=C^{-1}(+1)$:

\begin{itemize}
\item Each linear functional $f:\R^d \to \R$ gives a sign vector $(\operatorname{sign} f(v_i))_{i\in [\ell]}$. These are called the  \defn{covectors} of $\matr_V$, and those with minimal support (where the support of a sign vector is $C^+\cup C^- = \{i: C(i)\ne 0\}$) are called \defn{cocircuits}. Covectors with maximal support, that is, with no zeroes, are called \defn{topes} of $\matr_V$.

\item Each linear dependence, that is, each $\lambda\in \R^{[\ell]}$ with $\sum_i \lambda_i v_i=0$, induces the sign vector $(\operatorname{sign}(\lambda_i))_{i\in [\ell]}$. These are called the  \defn{vectors} of $\matr_V$, and those with minimal support are called \defn{circuits}.
\end{itemize}

A basic well-known fact is that:

\begin{lemma}
\label{lemma:zonotope-faces}
The covectors of $\matr_V$ are bijection with the faces of $\zono_V$. The bijection is order reversing: faces $F_1$ and $F_2$ satisfy $F_1\subset F_2$ if and only if the corresponding sign vectors $(C_1,^-, C_1^+)$ and $(C_2,^-, C_2^+)$ satisfy $C_2^-\subset C_1^-$ and $C_2^+\subset C_1^+$.

Hence, cocircuits and topes of $\matr_V$ biject to facets and vertices of $\zono_V$.
\end{lemma}

\begin{proof}
Every face of a Minkowski sum is a Minkowski sum of faces of the summands. More precisely, by Corollary~\ref{coro:mink-support}, the face of $\zono_V$ maximizing a certain linear functional $f$ with covector $(C^-,C^+)$ equals
\[
\sum_{i\in C^-} p_i + \sum_{i\in C^+} q_i + \sum_{i\in C^0} [p_i,q_i],
\]
where $C^0=[n]\setminus (C^-\cup C^+)$.
This gives the stated bijection, and the formula clearly implies the bijection to reverse containmenet order of faces.
\end{proof}

\medskip

Let us now come to the case of a zonotrope $\zono_\tree$ associated to a certain metric tree $\tree$. As in the previous section, we regard $\tree$ as a collection of splits $(S_1, T_1), \dots, (S_\ell,T_\ell)$. 
Let $\matr_\tree$ be the oriented matroid of $\zono_\tree$.
In order to apply~\ref{lemma:zonotope-faces} we need to choose which of the two vectors $\pm w_i(\dsone_{T_i}-\dsone_{S_i})$ we consider as the generator $v_i$ of $\zono_\tree$. 
But once any such choice is made we have a canonical bijection between sign vectors $\{-1,0,1\}^\ell$ and \defn{(perhaps partial) orientations} of the edges of $\tree$. 
Since changing the sign of a certain $v_i$ reverses both the orientation of the corresponding edge and the sign of the $i$-th coordinate in every sign vector of the oriented matroid, we can unambiguously bypass the choice of $v_i$'s and represent  sign vectors in the oriented matroid $\matr_\tree$ of $\zono_\tree$ as partial orientations of $\tree$.

In this setting, Equation~\eqref{eq:support} and Lemma~\ref{lemma:zonotope-faces} translate to the following:

\begin{lemma}
\label{lemma:zonotrope-facets}
Let $\zono_\tree$ be a zonotrope, with the above notation for its splits.
For each $i,j\in [n]$ the face maximized by the functional $x_j-x_i$ orients a split $(S_k,T_k)$ if and only if $i$ and $j$ lie in opposite sides of the split, and in this case the orientation is from the side containing $i$ to the side containing $j$.
\end{lemma}

That is to say, the face maximizing $x_j-x_i$ corresponds to orienting the path $[i,j]$ in $\tree$ from $i$ to $j$ and leaving unoriented the edges that do not lie along the path.
In order to relate this to graphical matroids, recall that an \defn{apex-tree} or \defn{quasi-tree} is a (perhaps not simple) graph $\graph$ with a distinguished node contained in all cycles. Put differently, such that $\graph\setminus \infty$ is a forest, where $\infty$ denotes the distinguished vertex.

\begin{definition}
\label{defi:apex-tree}
Let $\tree=(N,E,s)$, where $s:[n]\to N$, be a labelled tree with $n$ sites. We call \defn{apex-tree} of $\tree$, and denote it $\overline\tree$, the apex-tree obtained from $\tree$ by identifying all sites as a single vertex.
\end{definition}

\begin{corollary}
\label{corollary:zonotrope-cycles}
Every oriented cycle of $\overline\tree$ is the covector of $\matr_\tree$ corresponding to some functional $x_i-x_j$. Conversely, for every $i,j\in [n]$ the covector of $x_i-x_j$ is a disjoint union of cycles in $\overline\tree$.
\end{corollary}

\begin{proof}
Every path between sites in $\tree$ becomes a disjoint union of cycles in $\overline\tree$, with the individual cycles bijecting to paths that do not go through any intermediate site.
\end{proof}

That is to say, $\matr_\tree$ is the cographic matroid of the apex-tree $\overline \tree$.
Since apex-trees are planar and their duals are precisely the outer-planar graphs, we conclude the following more precise version of Theorem~\ref{thm:main}.

\begin{theorem}
The following classes of matroids coincide:
\begin{enumerate}
\item The linear matroids of zonotropes.
\item The cographic matroids of apex-trees.
\item The graphic matroids of outer-planar graphs.
\end{enumerate}
\end{theorem}

The above shows that (pairs of) facets of the zonotrope $\zono_\tree$ correspond bijectively to paths among sites that do not go through intermediate sites.

It is also instructive to derive a combinatorial characterization of vertices of $\zono_\tree$.
Since the oriented matroid of our zonotope is the cographic oriented matroid of the apex-tree $\overline \tree$, vertices correspond to \defn{totally cyclic orientations} of $\overline \tree$, that is, orientations of $\tree$ with the property that no path between sites has all edges oriented in the same direction along the path.
Such orientations admit the following equivalent characterizations:

\begin{theorem}
\label{thm:vertices}
Let $\tree$ be a metric tree. The following properties are equivalent for an orientation of $\tree$:
\begin{enumerate}
\item The orientation, understood as a signed subset, represents a vertex of $\zono_\tree$.
\item The orientation is totally cyclic in $\overline \tree$.
\item Every arc lies in a directed path between sites of $\tree$.
\item No unlabelled node of $\tree$ is a sink or a source.
\item Every cut of $\tree$ (understood as a bipartition of its nodes) with all the sites on the same side has arcs traversing the cut in both directions.
\end{enumerate}
\end{theorem}

\begin{proof}
The equivalence between (1) and (2) is Corollary~\ref{corollary:zonotrope-cycles} and that of (2) and (3) is straightforward. 

For (5)$\Rightarrow$(4) observe that if an unlabelled node is a sink or a source, the cut having only that node on one side has all arcs traversing the cut in the same direction.

For (4)$\Rightarrow$(3), suppose that a certain arc $e$ does not lie in any directed path between sites. Then, any maximal directed path containing $e$ must have an end-point that is not a site but is a sink or a source, a contradiction with (4).

For (3)$\Rightarrow$(5), consider an arbitrary cut with all sites on the same side, and let $e$ be an arc traversing the cut. Since $e$ is part of some directed path between sites, along that path there must be an arc traversing the cut in the opposite direction.
\end{proof}

Finally, let us see that the metric tree $\tree$ is naturally embedded in the zonotrope $\zono_\tree$.
Consider $\tree$ as a topological space, glued from segments of lengths $w_1,\dots,w_\ell$. To each point $a\in \tree$ we assign the point
\[
\phi(a):=(\dist_\tree(p, s(i))_{i\in [n]} \in \T^{n-1},
\] 
where $\dist_\tree$ is the natural metric in $\tree$ when the $i$-th edge is given length $i$. In $\T^{n-1}$ we consider the  tropical distance
\begin{equation*}\label{eq:dist}
  \dist_{\T^{n-1}}(P,Q) \ = \frac12\left[ \max_{i\in [n]} \left(P_i-Q_i\right) - \min_{j\in [n]} \left(P_j-Q_j\right)\right] %\ = \ \max_{i,j\in [n]}(P_i-Q_i-P_j+Q_j) \enspace .
\end{equation*}

\begin{proposition}
\label{prop:embedding}
The map $\phi: \tree \to \zono_\tree$ is an isometric embedding and it sends and it sends the sites of $\tree$ to the  min-vertices of $\zono_\tree$. 
\end{proposition}

\begin{proof}
The points $\phi(s(i))$ are the rows of the distance matrix $d_\tree$, already used in the proof of~\cref{lemma:distance_polyhedron}. As said after the lemma, they are indeed the min-vertices of the corresponding polytrope $\zono_\tree$.

To prove that $\phi$ is isometric we proceed in three steps. For points of the form $s(i)$ and $s(j)$ we have
\[
\dist_{\tree}(s(i), s(j)) =d_\tree(i,j)
\]
and
\begin{align*}
 & \dist_{\T^{n-1}}(\phi(s(i), \phi(s(j)) =\\
 = &\dist_{\T^{n-1}}( (d_\tree(i,k)_{k\in [n]}, d_\tree(j,k)_{k\in [n]} )=\\
    =&\frac12\left[ 
       \max_{k\in [n]} \left(d_\tree(i,k)-d_\tree(j,k)\right) 
       +\max_{k\in [n]} \left(d_\tree(j,k)-d_\tree(i,k)) \right)
    \right] 
\end{align*}
The triangle inequality implies the latter to be bounded above by $d_\tree(i,j)$, and equality is implied by letting $k=j$ in the first $\max$ and $k=i$ in the second.

If we now consider an arbitrary point $a\in \tree$, we can think of it as an additional site and look at the corresponding zonotrope $\zono'_\tree \subset \T^n$ and extended tree metric $d'_\tree$. The previous case gives:
\[
\dist_{\T^{n-1}}(\phi(a), \phi(s(i)) \le 
\dist_{\T^{n}}(\phi(a), \phi(s(i)) =
\dist_{\tree}(a, s(i)).
\]
On the other hand, if $i$ and $j$ are sites with the path from $i$ to $j$ in $\tree$ passing through $a$ (which exist by our definition of metric tree) we have that
\[
\dist_{\tree}(a, s(i) ) + \dist_{\tree}(a, s(j)) = \dist_{\tree}(s(i), s(j)) 
\]
and putting these two things together we have
\begin{align*}
&\dist_{\T^{n-1}}(\phi(a), \phi(s(i)) + \dist_{\T^{n-1}}(\phi(a), \phi(s(j))) \ge \dist_{\tree}(s(i), s(j)) = \\
= &\dist_{\T^{n-1}}(\phi(s(i)), \phi(s(j))).
\end{align*}
This inequality implies that the opposite inequality stated above is in fact an equality.

The case of arbitrary points $a$ and $b$ follows from the same ideas adding both as sites.
\end{proof}

\begin{figure}[htb]
\centerline{
\includegraphics[width=0.45\linewidth]{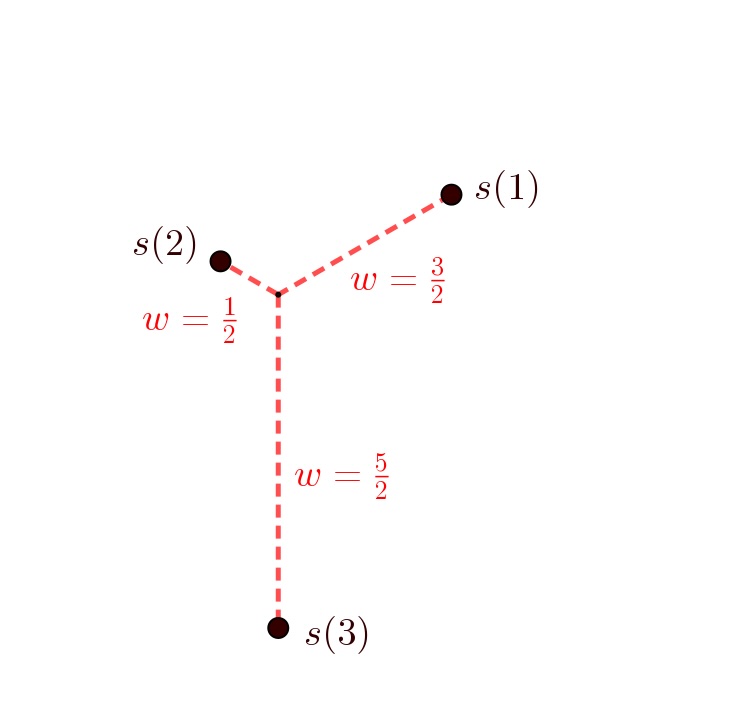}\quad
\includegraphics[width=0.45\linewidth]{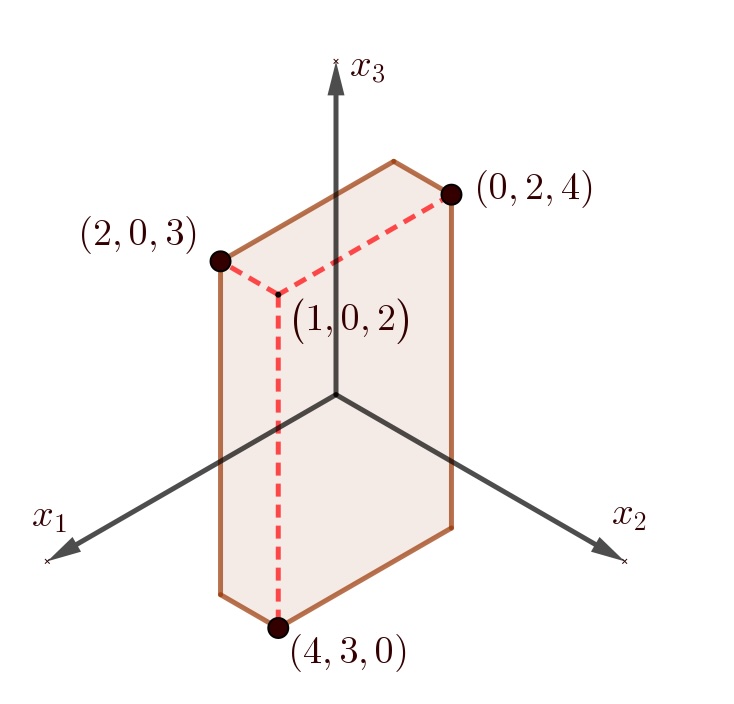}
}
\caption{Left: A metric tree on three nodes whose distance functions is the matrix $d_2$ from Example~\ref{ex:hexagon}. Right: the same zonotrope from the right of Figure~\ref{fig:hexagon-eqs}, with the tree isometrically embedded in it.}
\label{fig:hexagon-tree}
\end{figure}

Figure~\ref{fig:hexagon-tree} shows the metric tree and the corresponding embedding for the $\dszero$-symmetric zonotrope on the right part of Figure~\ref{fig:hexagon-eqs}.

\bibliographystyle{alpha}
\bibliography{zonotropes}

@article{GalashinPostnikov2023,
  title = {Purity and Separation for Oriented Matroids},
  volume = {289},
  ISSN = {0065-9266},
  url = {http://dx.doi.org/10.1090/memo/1439},
  DOI = {10.1090/memo/1439},
  number = {1439},
  journal = {Memoirs of the American Mathematical Society},
  publisher = {American Mathematical Society (AMS)},
  author = {Galashin,  Pavel and Postnikov,  Alexander},
  year = {2023},
  month = Aug 
}

@article{Vershik2015,
  title = {Classification of Finite Metric Spaces and Combinatorics of Convex Polytopes},
  volume = {1},
  ISSN = {2199-6806},
  url = {http://dx.doi.org/10.1007/s40598-014-0005-z},
  DOI = {10.1007/s40598-014-0005-z},
  number = {1},
  journal = {Arnold Mathematical Journal},
  publisher = {Association for Mathematical Research},
  author = {Vershik,  A. M.},
  year = {2015},
  month = Jan,
  pages = {75–81}
}

@article{Postnikov2009,
    author = {Postnikov, Alexander},
    title = {Permutohedra, Associahedra, and Beyond},
    journal = {International Mathematics Research Notices},
    volume = {2009},
    number = {6},
    pages = {1026-1106},
    year = {2009},
    month = {01},
    issn = {1073-7928},
    doi = {10.1093/imrn/rnn153},
    url = {https://doi.org/10.1093/imrn/rnn153},
    eprint = {https://academic.oup.com/imrn/article-pdf/2009/6/1026/18937162/rnn153.pdf},
}

@incollection {Edmonds1970,
    AUTHOR = {Edmonds, Jack},
     TITLE = {Submodular functions, matroids, and certain polyhedra},
 BOOKTITLE = {Combinatorial {S}tructures and their {A}pplications ({P}roc.
              {C}algary {I}nternat. {C}onf., {C}algary, {A}lta., 1969)},
     PAGES = {69--87},
 PUBLISHER = {Gordon and Breach, New York-London-Paris},
      YEAR = {1970},
   MRCLASS = {05.35},
  MRNUMBER = {270945},
MRREVIEWER = {A.\ W.\ Ingleton},
}

@article{ChartrandHarary1967,
author = {Chartrand, Gary and Harary, Frank},
journal = {Annales de l'I.H.P. Probabilités et statistiques},
language = {eng},
number = {4},
pages = {433-438},
publisher = {Gauthier-Villars},
title = {Planar Permutation Graphs},
url = {http://eudml.org/doc/76875},
volume = {3},
year = {1967},
}

@book{Schrijver2003combinatorial,
  author    = {Schrijver, Alexander},
  title     = {Combinatorial Optimization: Polyhedra and Efficiency},
  series    = {Algorithms and Combinatorics},
  volume    = {24},
  publisher = {Springer},
  year      = {2003},
  isbn      = {978-3-540-44389-6}
}

@article {JoswigKulas,
    AUTHOR = {Joswig, Michael and Kulas, Katja},
     TITLE = {Tropical and ordinary convexity combined},
   JOURNAL = {Adv. Geom.},
  FJOURNAL = {Advances in Geometry},
    VOLUME = {10},
      YEAR = {2010},
    NUMBER = {2},
     PAGES = {333--352},
      ISSN = {1615-715X,1615-7168},
   MRCLASS = {14T05 (52A01)},
  MRNUMBER = {2629819},
MRREVIEWER = {Thomas\ Baier},
       DOI = {10.1515/ADVGEOM.2010.012},
       URL = {https://doi.org/10.1515/ADVGEOM.2010.012},
}

@book {PacStu,
     TITLE = {Algebraic statistics for computational biology},
    EDITOR = {Pachter, Lior and Sturmfels, Bernd},
 PUBLISHER = {Cambridge University Press, New York},
      YEAR = {2005},
     PAGES = {xii+420},
      ISBN = {978-0-521-85700-0; 0-521-85700-7},
   MRCLASS = {92-06 (62-06)},
  MRNUMBER = {2205865},
       DOI = {10.1017/CBO9780511610684},
       URL = {https://doi-org.unican.idm.oclc.org/10.1017/CBO9780511610684},
}

@book {Joswig-etc,
    AUTHOR = {Joswig, Michael},
     TITLE = {Essentials of tropical combinatorics},
    SERIES = {Graduate Studies in Mathematics},
    VOLUME = {219},
 PUBLISHER = {American Mathematical Society, Providence, RI},
      YEAR = {2021},
     PAGES = {xx+398},
      ISBN = {978-1-4704-6653-4},
   MRCLASS = {14T15 (05E14 14T90 52Bxx 90C24)},
  MRNUMBER = {4423372},
MRREVIEWER = {Christopher\ Eur},
       DOI = {10.1090/gsm/219},
       URL = {https://doi-org.unican.idm.oclc.org/10.1090/gsm/219},
}

@article{Delucchi_et_al,
    author={Emanuele Delucchi and Lukas K{\"u}hne and Leonie M{\"u}hlherr},
    title={Combinatorial invariants of finite metric spaces and the {Wasserstein} arrangement},
    journal={S\'eminaire Lotharingien de Combinatoire XX (2025)},
    volume={Proceedings of the 37th Conference on Formal Power Series and Algebraic Combinatorics (Sapporo)},
    year={2025},
    pages={Article \#5, 12 pp.}
}

@article {LaPo-polyposi,
    AUTHOR = {Lam, Thomas and Postnikov, Alexander},
     TITLE = {Polypositroids},
   JOURNAL = {Forum Math. Sigma},
  FJOURNAL = {Forum of Mathematics. Sigma},
    VOLUME = {12},
      YEAR = {2024},
     PAGES = {Paper No. e42, 67},
      ISSN = {2050-5094},
   MRCLASS = {52B40 (05B35 20F55 52B12)},
  MRNUMBER = {4718184},
MRREVIEWER = {Winfried\ Hochst\"attler},
       DOI = {10.1017/fms.2024.11},
       URL = {https://doi-org.unican.idm.oclc.org/10.1017/fms.2024.11},
}

@incollection {LaPo-alcovedII,
    AUTHOR = {Lam, Thomas and Postnikov, Alexander},
     TITLE = {Alcoved polytopes {II}},
 BOOKTITLE = {Lie groups, geometry, and representation theory},
    SERIES = {Progr. Math.},
    VOLUME = {326},
     PAGES = {253--272},
 PUBLISHER = {Birkh\"auser/Springer, Cham},
      YEAR = {2018},
      ISBN = {978-3-030-02190-0; 978-3-030-02191-7},
   MRCLASS = {52B12 (05E10 20F55)},
  MRNUMBER = {3890212},
MRREVIEWER = {Gabriel\ K.\ Cunningham},
       DOI = {10.1007/978-3-030-02191-7\_10},
       URL = {https://doi-org.unican.idm.oclc.org/10.1007/978-3-030-02191-7_10},
}

@article {LaPo-alcovedI,
    AUTHOR = {Lam, Thomas and Postnikov, Alexander},
     TITLE = {Alcoved polytopes. {I}},
   JOURNAL = {Discrete Comput. Geom.},
  FJOURNAL = {Discrete \& Computational Geometry. An International Journal
              of Mathematics and Computer Science},
    VOLUME = {38},
      YEAR = {2007},
    NUMBER = {3},
     PAGES = {453--478},
      ISSN = {0179-5376,1432-0444},
   MRCLASS = {52B12 (52B40)},
  MRNUMBER = {2352704},
MRREVIEWER = {Jes\'us\ A.\ De Loera},
       DOI = {10.1007/s00454-006-1294-3},
       URL = {https://doi-org.unican.idm.oclc.org/10.1007/s00454-006-1294-3},
}

@book {OMbook,
    AUTHOR = {Bj\"{o}rner, Anders and Las Vergnas, Michel and Sturmfels, Bernd
              and White, Neil and Ziegler, G\"{u}nter M.},
     TITLE = {Oriented matroids},
    SERIES = {Encyclopedia of Mathematics and its Applications},
    VOLUME = {46},
 PUBLISHER = {Cambridge University Press, Cambridge},
      YEAR = {1999},
     PAGES = {xii+548},
      ISBN = {0-521-77750-X},
   MRCLASS = {52B40 (05B35 52C35)},
  MRNUMBER = {1744046},
       DOI = {10.1017/CBO9780511586507},
       URL = {https://doi.org/10.1017/CBO9780511586507},
}

@book {AhujaMagnantiOrlin,
    AUTHOR = {Ahuja, Ravindra K. and Magnanti, Thomas L. and Orlin, James B.},
     TITLE = {Network Flows: Theory, Algorithms, and Applications},
 PUBLISHER = {Prentice Hall, Englewood Cliffs},
      YEAR = {1993},
     PAGES = {xix+846},
      ISBN = {0-13-617549-X},
}

@inproceedings{Buneman,
title = "The Recovery of Trees from Measures of Dissimilarity",
author = "Peter Buneman",
year = "1971",
language = "English",
isbn = "9780852242131",
pages = "387--395",
booktitle = "Mathematics the the Archeological and Historical Sciences",
publisher = "Edinburgh University Press, UK",

}

@book{SempleSteel,
  title={Phylogenetics},
  author={Semple, Charles and Steel, Mike},
  volume={24},
  year={2003},
  publisher={Oxford University Press}
}

\end{document}